\documentclass[11pt]{amsart}
\usepackage[T1]{fontenc}
\usepackage{lmodern,microtype}
\usepackage[hmargin=1in,vmargin=0.9in]{geometry}
\usepackage{amsmath,amssymb,mathtools,xcolor,tikz,needspace}
\usepackage[colorlinks=true,linkcolor=black,citecolor=black,urlcolor=blue!45!black]{hyperref}
\newtheorem{theorem}{Theorem}[section]
\newtheorem{proposition}[theorem]{Proposition}
\newtheorem{lemma}[theorem]{Lemma}
\newtheorem{corollary}[theorem]{Corollary}
\theoremstyle{remark}

\numberwithin{equation}{section}

\hypersetup{pdftitle={Intersections of standard invariants of commuting square subfactors},pdfauthor={Remus Nicoara}}
\newcommand{\C}{\mathbb C}
\newcommand{\tr}{\operatorname{tr}}
\newcommand{\Span}{\operatorname{span}}
\newcommand{\TL}{\mathrm{TL}}
\newcommand{\PP}{\mathcal P}
\newcommand{\QQ}{\mathcal Q}
\newcommand{\GG}{\mathcal G}

\title[Intersections of commuting square standard invariants]{Intersections of standard invariants\\ of commuting square subfactors}
\author{Remus Nicoar\u{a}}
\newcommand{\authorcontact}{%
  \par\vspace{-0.4\baselineskip}%
  {\centering\small Department of Mathematics, University of Tennessee, Knoxville, TN, USA\par
  \href{mailto:rnicoara@utk.edu}{\nolinkurl{rnicoara@utk.edu}}\par}%
  \vspace{0.3\baselineskip}%
}
\date{}
\begin{document}
\begin{abstract}
We consider intersections of standard invariants of subfactors arising from finite-dimensional nondegenerate Markov commuting squares with a common connected upper horizontal inclusion graph and compatible graph planar algebra embeddings. We prove that finite intersections, as well as arbitrary intersections that have finite depth, are realized by a single such commuting square. We show that infinite intersections of finite-depth standard invariants can yield nonamenable standard invariants and need not be realizable by a single finite-dimensional commuting square. In previous work \cite{N10}, the author constructed an intermediate subfactor by decomposing the commuting square of a Di\c{t}\u{a}--Haagerup matrix with two inner Hadamard matrices of the same order. We show that, with a common row labeling, the standard invariant of the upper inclusion is the intersection of the standard invariants of these two matrices in the spin planar algebra. As an application, we construct Temperley--Lieb subfactors by intersecting non-Temperley--Lieb standard invariants, using commuting squares not of spin-model form. By intersecting two finite-depth spin-model standard invariants, we also realize Jones' irreducible index-four subfactor with principal graph $A_\infty$ as the upper intermediate inclusion of a spin-model subfactor associated to an order-eight Butson Hadamard matrix. This inclusion admits no spin-model realization.
\end{abstract}
\maketitle
\authorcontact
\raggedbottom

\section{Introduction}
Let $A,B,C,D$ be finite-dimensional von Neumann algebras with unital inclusions
\begin{equation}\label{eq:general-square}
\begin{matrix}
 A&\subset&B\\
 \cup&&\cup\\
 C&\subset&D,
\end{matrix}
\end{equation}
and let $\tau$ be a faithful normalized trace on $B$. Write $E_X$ for the $\tau$-preserving conditional expectation onto $X$. The square \eqref{eq:general-square} is a commuting square if $E_AE_D=E_C$, and is nondegenerate if, in addition, $\Span(AD)=B$. The commuting square condition was introduced by S.~Popa in \cite[Lemma~1.2.2]{Pop83a}, with the case of scalar intersection studied in \cite[Lemma~2.1 and Definition~2.2]{Pop83b}. The notion of nondegeneracy is also due to Popa; see \cite[Section~1.1.5]{Pop94}.

We require all four inclusions to be Markov with respect to $\tau$, with common Markov index $\lambda$ for the horizontal inclusions and $\nu>1$ for the vertical inclusions. Recall that for an inclusion with matrix $\Lambda$ the Markov condition means that the minimal projection traces in the larger algebra form a positive $\|\Lambda\|^2$-eigenvector of $\Lambda^t\Lambda$. We assume that the two vertical inclusion graphs and the graph of $A\subset B$ are connected, allowing the graph of $C\subset D$ to be disconnected (see Section~2.1).

Iterating the Jones basic construction vertically, using the same Jones projections $f_j$ in both columns, gives the diagram
\[
\begin{matrix}
 \vdots&&\vdots\\
 A^{(3)}&\subset&B^{(3)}\\
 \cup&&\cup\\
 A^{(2)}&\subset&B^{(2)}\\
 \cup&&\cup\\
 A=A^{(1)}&\subset&B=B^{(1)}\\
 \cup&&\cup\\
 C=A^{(0)}&\subset&D=B^{(0)}.
\end{matrix}
\]
At each step the adjacent rows form another nondegenerate Markov commuting square. The column limits $N=(\bigcup_j A^{(j)})''$ and $M=(\bigcup_j B^{(j)})''$ in the tracial representation give an inclusion of hyperfinite II$_1$ factors of index $[M:N]=\lambda=\|\Gamma\|^2$, where $\Gamma$ is the inclusion graph of $A\subset B$ \cite{JS97}.

Let $M_{-1}=N\subset M_0=M\subset M_1\subset\cdots$ be the Jones tower. We view the standard invariant as a planar algebra \cite{J99}, with box spaces $\PP_{n,+}=N'\cap M_{n-1}$ and $\PP_{n,-}=M'\cap M_n$ for $n\geq1$. Ocneanu compactness realizes these spaces in the horizontal basic construction tower of \eqref{eq:general-square} \cite{JS97}. The graph planar algebra embedding theorem of Bisch and C\'aceres \cite[Theorem~5.1]{BC24} realizes the standard invariant as a planar subalgebra of the graph planar algebra $\GG(\Gamma)$; we explain the extension to a disconnected lower horizontal graph in Section~2.1.

Popa proved that a sublattice of a standard lattice is itself standard and is realized as the lattice of higher relative commutants of a subfactor \cite[Corollary~2.5 and Theorem~2.6]{Pop95}. Fix a nonempty family of commuting squares as above with the same upper horizontal inclusion graph $\Gamma$, and use the chosen path-space identifications to embed their standard invariants $\PP_i$ in $\GG(\Gamma)$. In the two rows of higher relative commutants, the entrywise intersections are precisely the box spaces $\QQ_{n,\pm}=\bigcap_i(\PP_i)_{n,\pm}$. The Jones projections belong to every $\PP_i$, and the inclusion tangles and normalized caps restrict to the inclusions and trace-preserving conditional expectations on these intersections. The intersection is therefore a sublattice of each constituent lattice, so Popa's theorem shows that it is standard.

In planar algebra terms, all tangles and the involution restrict to $\QQ$, which inherits scalar $0$-box spaces, a positive spherical trace and the common modulus. The intersection depends on the chosen embeddings in $\GG(\Gamma)$. We ask when this standard invariant can be realized by a single finite-dimensional commuting square.

The relative position and intersections of spin-model subfactors inside a common hyperfinite factor have been studied by Bakshi and Guin \cite{BGrel25,BG25} and by Bakshi, Ghosh and Kumar \cite{BGK26}. Our approach is different: rather than intersecting the subfactors themselves, we intersect their standard invariants in a common graph planar algebra and study the realization of the resulting planar algebras by finite-dimensional commuting squares. In particular, the intersection of the embedded standard invariants can have infinite depth even when the two subfactors are isomorphic and have finite depth (Theorem~\ref{thm:four-tl}).

The commuting square construction grew out of the author's decomposition of Di\c{t}\u{a}--Haagerup commuting squares in \cite[Proposition~3.2(ii) and Corollary~3.3]{N10}. Let $H,K$ be complex Hadamard matrices of order $d\geq2$ with a common row labeling, and let $P(H),P(K)$ be the standard invariants of their associated subfactors, realized in the same spin planar algebra. Consider the Hadamard matrix
\[
 L=\begin{pmatrix}H&K\\H&-K\end{pmatrix}.
\]
In \cite{N10}, the commuting square associated to $L$ is decomposed into two adjacent commuting squares. Iteration of the basic construction vertically gives a tower $N_L\subset R_L\subset M_L$ with $[R_L:N_L]=2$ and $[M_L:R_L]=d$. We prove that
\[
 P(R_L\subset M_L)\cong P(H)\cap P(K),
\]
where $R_L\subset M_L$ is obtained by iterating the basic construction vertically in the right-hand commuting square of the decomposition. The same result holds for a Di\c{t}\u{a}--Haagerup matrix with any finite number of inner Hadamard matrices (Theorem~\ref{thm:family}).

The reason for the intersection is the form of the right-hand commuting square. After unitary conjugation, its lower row is the direct sum of the lower rows of the two spin-model commuting squares, whereas its upper row is obtained by tensoring their common upper row with $M_2(\C)$. This form is preserved by the horizontal basic construction. In the relative commutant formula of Ocneanu compactness, commutation with the off-diagonal matrix units of $M_2(\C)$ requires the two diagonal blocks to be equal. The common block must therefore belong to both relative commutants of the original Hadamard subfactors. In particular, the intersection can be Temperley--Lieb even when neither individual standard invariant is Temperley--Lieb.

In Section~2 we extend this observation to commuting squares with a common upper graph, allowing different matrix sizes, by enlarging corresponding matrix summands. Section~3 treats arbitrary intersections and shows that an intersection of finite depth is already the intersection of a finite subfamily. In particular, the construction of Section~2 realizes every such finite-depth intersection by a single commuting square.

In Section~4 we derive the Hadamard intersection result above from the finite intersection theorem of Section~2. In Section~5 we prove an all-degree intersection identity for tensor-product Hadamard matrices, one of which is relabeled by a single row transposition. This gives explicit commuting squares of non-spin-model form whose associated subfactors have Temperley--Lieb standard invariants, including a sixth-root example of order 28 and infinite families of real examples. In Section~6 we show that no finite subfamily determines a certain infinite intersection in order four. We also exhibit two equivalent Hadamard matrices of order four, each with finite-depth standard invariant, whose embedded standard invariants intersect in $\TL(2)$. The corresponding Hadamard matrix of order eight has tenth-root entries, and its upper intermediate inclusion is isomorphic to Jones' irreducible index-four subfactor with principal graph $A_\infty$ \cite{J83,Pop94}. Thus we recover, from an order-eight Butson Hadamard matrix, the classical inclusion of fixed-point algebras for the product action of $\mathrm{SU}(2)$ (see \cite[Section~3.9]{Pop23}). By the classification of order-four Hadamard subfactors \cite{Bur15}, this upper inclusion is not isomorphic to any spin-model subfactor. Moreover, since the two original standard invariants have finite depth while their intersection has principal graph $A_\infty$, this example shows that even a finite intersection need not preserve finite depth. In Section~7 we identify intersections of the standard invariants of finite marked groups with diagonal standard invariants. At each square integer index $d^2$, $d\geq3$, this gives continuum many pairwise nonisomorphic principal graphs, and also examples in which amenability is not preserved under infinite intersections.

\medskip
\noindent\textbf{Acknowledgments.} I am grateful to Dietmar Bisch, Vaughan Jones and Sorin Popa for discussions over the years on topics related to this paper.

\section{Finite intersections of commuting square standard invariants}
\subsection{Conventions and the common ambient algebra}
For a unital inclusion $X\subset Y$ of finite-dimensional von Neumann algebras, let $K$ denote its inclusion matrix, with rows indexed by the simple summands of $X$ and columns by those of $Y$. If $t_Y$ denotes the vector of traces of minimal projections, the Markov condition of index $\mu$ (the squared norm of the inclusion graph) is
\begin{equation}\label{eq:markov}
 t_X=Kt_Y,\qquad K^t t_X=\mu t_Y.
\end{equation}
We allow disconnected inclusion graphs, provided these equations hold with a common index on all connected components and faithful traces. Throughout Sections~2--3 we consider commuting squares of finite-dimensional algebras satisfying the following hypotheses: all four inclusions are unital and Markov, the two horizontal squared graph norms are equal to $\lambda$, the two vertical squared graph norms are equal to $\nu>1$, the vertical inclusion graphs and the upper horizontal inclusion graph are connected, and
\[
 E_A E_D=E_C,\qquad \Span(AD)=B.
\]
All expectations preserve the normalized trace of $B$. The adjoint of the spanning identity gives $\Span(DA)=B$ as well. The usual basic-construction and nondegeneracy results apply to such a commuting square, including when the lower horizontal graph is disconnected (see \cite[Appendices A and C]{BCEGP}). Its column limits are hyperfinite II$_1$ factors, with index $\lambda$.

Let $A_0=A\subset A_1=B\subset A_2\subset\cdots$ be the horizontal tower and let $D_0=C\subset D_1=D\subset D_2\subset\cdots$ be the corresponding lower tower, with common horizontal Jones projections. For the column subfactor, Ocneanu compactness gives, in the actual upper tower,
\begin{equation}\label{eq:compact-general}
 \PP_{n,+}=A_0'\cap D_n,\qquad \PP_{n,-}=A_1'\cap D_{n+1},\qquad n\geq 1.
\end{equation}
We use the form of compactness in \cite[Theorem C.1]{BCEGP}, applied to the commuting square with lower row $D_0\subset D_n$ and upper row $A_0\subset A_n$ (with the columns iterated vertically). The right vertical inclusion $D_n\subset A_n$ is Markov by the basic construction for nondegenerate commuting squares. For the negative shading, apply the same theorem with initial horizontal level $1$ instead of $0$. The ambient box spaces are $A_0'\cap A_n$ and $A_1'\cap A_{n+1}$. These spaces, with the path-space operations and the Perron--Frobenius weights, give the graph planar algebra $\GG(\Gamma)$, where $\Gamma$ is the graph of $A_0\subset A_1$. This is the canonical planar $*$-algebra of the finite-dimensional Markov inclusion $A_0\subset A_1$ by \cite[Theorem~3.28]{JP11}. We explain the extremality and planar-algebra compatibility when the lower horizontal graph is disconnected. In a nondegenerate commuting square a Pimsner--Popa basis $\{s\}$ for the lower horizontal inclusion, with the convention $x=\sum_s sE_C(s^*x)$ for $x\in D$, is also a basis of the upper inclusion; this follows from the reconstruction formula on products $da$, $d\in D$, $a\in A$. Such a basis remains a basis in the subsequent rows and the limit. In particular, for $x\in N'\cap M\subset A'\cap B$, the two traces on the first relative commutant are given by $E_A(x)$ and by the normalized basis sum $\lambda^{-1}\sum_s sxs^*$ in $B'\cap B$. Both expressions are scalars (identified with scalar multiples of the identity) since the column limits are factors. The latter is the usual formula for the conditional expectation from the commutant of $N$ onto the commutant of $M$, using the normalized trace of the commutant basic construction.

To see that these two scalars agree, write $x$ in the summands of $A'\cap B$ with multiplicity-matrix entries $x_{vw}\in M_{\Lambda_{vw}}(\C)$. Write $t_v$ and $u_w$ for the traces of minimal projections in $A$ and $B$, respectively, so that $t=\Lambda u$, $\Lambda^t t=\lambda u$. The two expectations have components
\[
 r_v=\sum_w\frac{u_w}{t_v}\operatorname{Tr}(x_{vw}),\qquad
 l_w=\frac1\lambda\sum_v\frac{t_v}{u_w}\operatorname{Tr}(x_{vw}),
\]
where $\operatorname{Tr}$ denotes the unnormalized matrix trace. The first formula is the finite-dimensional conditional expectation. For the second, in each $w$-summand of $B$ use the matrix units with arbitrary row and with column $(v,1,\alpha)$, where $1$ is a fixed basis vector of the $v$-summand of $A$ and $1\leq\alpha\leq\Lambda_{vw}$ is a multiplicity index. Multiplying these matrix units by $\sqrt{t_v/u_w}$ gives a Pimsner--Popa basis of $B$ over $A$, as is seen by applying the expectation to the matrix units. Substitution in the normalized basis sum gives the displayed expression for $l_w$. Consequently $\sum_v t_v^2r_v=\lambda\sum_w u_w^2l_w$. Since $\sum_v t_v^2=\lambda\sum_w u_w^2$, and both families of components are constant, the two scalars agree. This proves extremality.

The identifications of \eqref{eq:compact-general} respect planar operations. We give the details of the cap operations in the proof of \cite[Theorem~5.1]{BC24}, since the lower horizontal graph need not be connected here. Write $A_j,D_j$ for the two horizontal towers as above. The right cap, after division by the modulus $\sqrt\lambda$, is the restriction of the trace-preserving expectation $E_{A_{j+n-1}}$ to $A_j'\cap D_{j+n}$, with $j=0,1$ for the two shadings. This expectation maps $D_{j+n}$ into $D_{j+n-1}$ by the commuting square property. The expectation at each subsequent vertical level restricts to this same map, again by the commuting square property, so the formula agrees with the right cap in the column subfactor tower.

For the left cap use a Pimsner--Popa basis $\{s\}\subset D_{j+1}$ of $D_{j+1}$ over $D_j$. By nondegeneracy this is also a basis of $A_{j+1}$ over $A_j$, and remains a basis at each subsequent vertical level. The left cap, divided by $\sqrt\lambda$, is the normalized basis sum
\[
 x\longmapsto\lambda^{-1}\sum_s sxs^*,\qquad x\in A_j'\cap D_{j+n}.
\]
It takes values in $A_{j+1}'\cap D_{j+n}$: commutation with $A_{j+1}$ follows from the basis formula for the commutant expectation, and membership in $D_{j+n}$ follows from $s\in D_{j+1}$. The same basis sum computes the commutant expectation for the column limits. For $j=1$ this is the formula in the shifted horizontal tower; the resulting relative commutant is identified with the positive box space by the usual basic-construction shift, which is the same in both towers since the horizontal Jones projections and their trace constants are common. Thus both cap formulas of \cite[Theorem~5.1]{BC24} agree in each degree and shading. No step requires connectivity of the lower horizontal graph: the basis reconstruction, expectations and Jones relations use the common Markov index on its components. Multiplication, involution, inclusions and Jones projections are inherited from the horizontal towers. These operations and the two caps determine the planar $*$-algebra structure by \cite[Theorem~2.50 and Corollary~2.51]{JP11}. Throughout, compatible identifications mean identifications of the path spaces with a labeled $\Gamma$ (including choices of bases for its edge multiplicity spaces).

We will use the following elementary property of this ambient realization.
\begin{lemma}\label{lem:corner}
Let $A\subset B$ be a finite-dimensional Markov inclusion with connected graph $\Gamma$, and let $p\in A$ have full central support in $A$. Then $pAp\subset pBp$, with normalized corner trace, has the same inclusion graph and Markov index. The horizontal tower of the corner is $pA_np$, with Jones projections $pe_j$. Compression $x\mapsto pxp$ gives isomorphisms
\[
 A'\cap A_n\longrightarrow (pAp)'\cap pA_np,\qquad
 B'\cap A_{n+1}\longrightarrow (pBp)'\cap pA_{n+1}p.
\]
Under compatible path-space identifications, these are the identity maps on the corresponding spaces of $\GG(\Gamma)$.
\end{lemma}
\begin{proof}
Write $A=\bigoplus_v\operatorname{End}(H_v)$ and
\[
 B=\bigoplus_w\operatorname{End}\Big(\bigoplus_v H_v\otimes E_{vw}\Big),
 \qquad \dim E_{vw}=\Lambda_{vw},
\]
where $\Lambda$ is the inclusion matrix of $\Gamma$. The projection $p$ replaces each $H_v$ by the nonzero space $p_vH_v$, without changing any of the multiplicity spaces $E_{vw}$. Equation \eqref{eq:markov} remains true after rescaling the trace, so the Markov index is unchanged. In the path model for the tower, compression replaces only the starting multiplicity spaces and leaves all the edge path spaces and their Perron--Frobenius weights unchanged. Thus the corner tower is the basic-construction tower with the indicated projections. A relative commutant element acts as the identity on the starting multiplicity spaces; compression is therefore an isomorphism on relative commutants and leaves its path coefficients unchanged. This works also from $B$ as starting algebra, since $p$ is full in $B$. All graph planar operations use only the edge path coefficients and the weight ratios, so the identifications preserve them. This assertion does not require the scalar traces of arbitrary ambient graph elements to agree for different starting matrix sizes; the scalar trace on a subfactor planar subalgebra is determined by its cap tangles.
\end{proof}

\Needspace{6\baselineskip}
\subsection{The construction of a single commuting square}
\begin{theorem}\label{thm:finite}
Let $\mathcal S_1,\ldots,\mathcal S_k$, $k\ge1$, be commuting squares satisfying the hypotheses of Section~2.1,
\[
 \mathcal S_i=\begin{matrix} A_i&\subset&B_i\\ \cup&&\cup\\ C_i&\subset&D_i.\end{matrix}
\]
Suppose their upper horizontal inclusion graphs are identified with the same connected graph $\Gamma$. Fix compatible path-space identifications of the corresponding standard invariants $\PP_i\subset\GG(\Gamma)$. Then there is a commuting square satisfying the same hypotheses, with upper graph $\Gamma$ whose column subfactor $N\subset M$ satisfies
\[
 [M:N]=\|\Gamma\|^2,\qquad \PP(N\subset M)\cong\bigcap_{i=1}^k\PP_i.
\]
If $\nu_i$ are the squared vertical graph norms of the original commuting squares, the new commuting square may be chosen with squared vertical graph norm $\sum_i\nu_i$.
\end{theorem}
\begin{proof}
Write $A_i=\bigoplus_v M_{a_{i,v}}(\C)$ and $B_i=\bigoplus_w M_{b_{i,w}}(\C)$, with multiplicity matrix $\Lambda$ independent of $i$. Define $\widehat A\subset\widehat B$ by
\[
 \widehat A=\bigoplus_v M_{\sum_i a_{i,v}}(\C),\qquad
 \widehat B=\bigoplus_w M_{\sum_i b_{i,w}}(\C),
\]
with inclusion matrix $\Lambda$. In the representation of Lemma~\ref{lem:corner}, take the direct sum of the starting spaces of the $A_i$ and use the fixed edge bases of $\Gamma$. This gives mutually orthogonal projections $p_i\in\widehat A$, each with full central support in $\widehat A$, summing to $1$, such that the corner inclusions are the prescribed $A_i\subset B_i$. Embed $C_i,D_i$ in their respective corners and consider
\begin{equation}\label{eq:finite-intersection-square}
 \boxed{\begin{matrix}
 \widehat A&\subset&\widehat B\\
 \cup&&\cup\\
 \displaystyle\bigoplus_i C_i&\subset&\displaystyle\bigoplus_i D_i.
 \end{matrix}}
\end{equation}
The direct sums here and below are block-diagonal sums in the upper algebras. The normalized Markov trace on $\widehat B$ restricts, after normalization, to the original Markov traces on $B_i$, by connectedness of $\Gamma$ and uniqueness of the Perron--Frobenius weight ratios.

For $x=\sum_i x_i$, $x_i\in D_i$, bimodularity over $\widehat A$ gives $E_{\widehat A}(x_i)=p_iE_{\widehat A}(x_i)p_i$. The normalized corner traces agree with those of the original commuting squares, so $E_{\widehat A}(x)=\sum_i E_{A_i}(x_i)\in\bigoplus_i C_i$. This proves the commuting square condition. Since $p_i$ has full central support in $\widehat A$ and $\Span(A_iD_i)=B_i$, we have $\Span(\widehat A D_i)=\widehat Bp_i$: indeed, write $1=\sum_j a_jp_i b_j$ with $a_j,b_j\in\widehat A$. For $x\in\widehat Bp_i$ each $p_i b_j x$ belongs to $p_i\widehat Bp_i=B_i=\Span(A_iD_i)$, so $x\in\Span(\widehat A D_i)$. Summing over $i$ gives nondegeneracy.

Let $K_i$ be the inclusion matrix of $C_i\subset A_i$. For the new left vertical inclusion the inclusion matrix is $K=(K_1^t,\ldots,K_k^t)^t$. The vector $t$ of minimal traces on $\widehat A$ is proportional, in the same vertex coordinates, to each original upper-left trace vector. Thus $K_i^t K_i t=\nu_i t$ for every $i$ and
\[
 K^tKt=\sum_i K_i^tK_it=\Big(\sum_i\nu_i\Big)t.
\]
The trace vector on the new lower-left corner is $Kt$, so \eqref{eq:markov} holds. The same computation on the right gives the same vertical Markov index. The new vertical graphs are connected, since each constituent graph connects all upper vertices. The upper horizontal Markov index is $\lambda=\|\Gamma\|^2$, and the lower horizontal Markov equations hold on each of its direct summands with that same index. Hence \eqref{eq:finite-intersection-square} satisfies the hypotheses of Section~2.1.

Horizontally extend \eqref{eq:finite-intersection-square}. If $\widehat A_n$ is the upper tower, its $p_i$-corner is the original upper tower $A_{i,n}$. Since the common horizontal Jones projections commute with $p_i$ and restrict in its corner to the original Jones projections, the algebra generated by the lower row and the first $n-1$ horizontal Jones projections is $\bigoplus_i D_{i,n}$. Indeed, $p_i$ already belongs to the lower row, so each summand can be generated separately. By \eqref{eq:compact-general}, the positive box space of the new subfactor is
\[
 \widehat A'\cap\Big(\bigoplus_i D_{i,n}\Big).
\]
For $x\in\widehat A'\cap\widehat A_n$, the condition on the right is precisely $p_i x p_i\in D_{i,n}$ for all $i$, as $x$ commutes with every $p_i$. By Lemma~\ref{lem:corner} the compressed elements have the same path coefficients. Thus the condition is that those common coefficients belong to each $\PP_{i,n,+}$. The proof in the negative shading uses $\widehat B'\cap\bigoplus_i D_{i,n+1}$ instead. All identifications are through the same graph planar algebra, so this gives an isomorphism of the full standard invariants. The horizontal Markov index gives the index.
\end{proof}

\begin{figure}[htbp]
\centering
\begin{tikzpicture}[x=0.85cm,y=0.78cm,font=\small]
  \draw[fill=black!5,rounded corners=2pt] (0,0) rectangle (10,2.4);
  \node at (5,2.05) {Matrix summand of $\widehat A$ (one vertex of $\Gamma$)};
  \draw[fill=black!14] (1.0,0.35) rectangle (4.0,1.62);
  \draw[fill=black!14] (6.0,0.35) rectangle (9.0,1.62);
  \draw[fill=black!4] (4.0,0.35) rectangle (6.0,1.62);
  \node at (2.5,0.99) {$p_1\widehat A p_1$};
  \node at (7.5,0.99) {$p_2\widehat A p_2$};
  \node[align=center,font=\scriptsize] at (5,0.99) {off-diagonal\\matrix units};
  \draw[fill=black!7,rounded corners=2pt] (1,-1.45) rectangle (4,-0.46);
  \draw[fill=black!7,rounded corners=2pt] (6,-1.45) rectangle (9,-0.46);
  \node at (2.5,-0.96) {$C_1$};\node at (7.5,-0.96) {$C_2$};
  \draw (2.5,-0.46)--(2.5,0.35);\draw (7.5,-0.46)--(7.5,0.35);
  \node[below] at (5,-1.5) {Summands in the lower row};
\end{tikzpicture}
\caption{The construction of $\widehat A$ at a vertex of $\Gamma$. Compression to the two corners gives the same path coefficients for any element commuting with $\widehat A$.}
\end{figure}
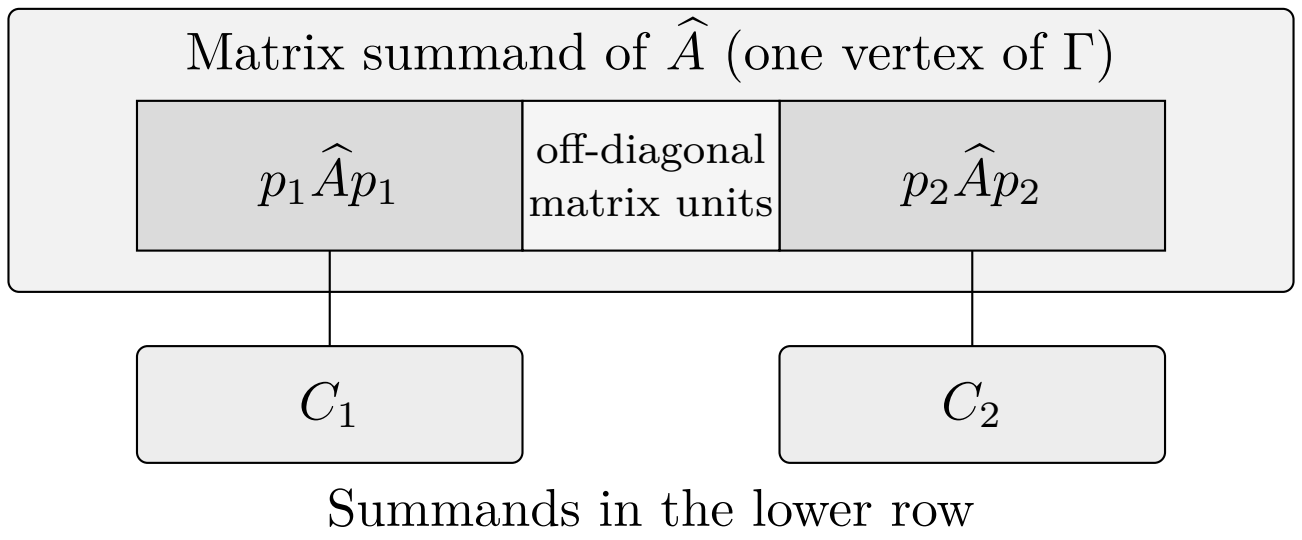

\begin{corollary}\label{cor:common}
If the original upper inclusions are all the very same inclusion $A\subset B$, the commuting square in Theorem~\ref{thm:finite} can be written
\[
 \begin{matrix}
 M_k(\C)\otimes A&\subset&M_k(\C)\otimes B\\
 \cup&&\cup\\
 \bigoplus_i C_i&\subset&\bigoplus_i D_i.
 \end{matrix}
\]
Its positive $n$-box space is $I_k\otimes(A'\cap\bigcap_i D_{i,n})$, and its negative $n$-box space is $I_k\otimes(B'\cap\bigcap_i D_{i,n+1})$.
\end{corollary}
\begin{proof}
This is the construction of Theorem~\ref{thm:finite} with equal starting multiplicity spaces. Commutation with $E_{ij}\otimes 1$ implies that the diagonal blocks of an element of the relative commutant are equal.
\end{proof}

\subsection{An averaged operator}
For commuting squares with a common upper tower, put $V_n=A'\cap A_n$ and denote by $E_{V_n}$ and $E_{D_{i,n}}$ the orthogonal projections in $L^2(A_n)$ onto the indicated subspaces (the trace-preserving conditional expectations). The operators
\[
 T_{i,n}=E_{V_n}E_{D_{i,n}}|_{V_n}
\]
are positive contractions, and their fixed spaces are $V_n\cap D_{i,n}$. For any strictly positive $c_i$ with $\sum_i c_i=1$, positivity gives
\begin{equation}\label{eq:general-angle}
 \ker\Big(I-\sum_i c_i T_{i,n}\Big)=\bigcap_i \ker(I-T_{i,n}).
\end{equation}
Indeed, the quadratic form of $I-\sum_i c_i T_{i,n}$ vanishes if and only if every nonnegative summand vanishes. Thus \eqref{eq:general-angle} gives a single operator computing each positive box space of the finite intersection. The same argument applies in the negative shading.

\Needspace{9\baselineskip}
\section{Arbitrary intersections of standard invariants}
\begin{proposition}\label{prop:arbitrary}
Let $\{\mathcal S_i:i\in I\}$ be a nonempty, possibly uncountable family of commuting squares satisfying the hypotheses of Section~2.1, with compatible identifications of their upper graphs with a finite connected bipartite graph $\Gamma$. Write $\PP_i\subset\GG(\Gamma)$ for their standard invariants. Then
\[
 \PP=\bigcap_{i\in I}\PP_i
\]
is a subfactor planar algebra of modulus $\|\Gamma\|$, and it is the intersection of a countable subfamily. In each fixed degree, the intersection of the box spaces is determined by a finite subfamily. In particular, for each degree $n$ there is a finite-dimensional commuting square with upper graph $\Gamma$ whose standard invariant agrees with $\PP$ through degree $n$ in both shadings, under the common graph planar algebra identification.
\end{proposition}
\begin{proof}
Each planar tangle applied to elements of the intersection has its value in every $\PP_i$, and the same holds for the involution. The two $0$-box spaces are scalar, the picture trace is positive definite and spherical, the modulus is common to all $\PP_i$, and each box space is finite dimensional. Thus $\PP$ is a subfactor planar algebra. By the reconstruction theorem \cite{Pop95,J99} it is the standard invariant of an extremal subfactor of index $\|\Gamma\|^2$.

For each $n\geq1$, start with one member of the family. If the intersection of the chosen box spaces is strictly larger than $\PP_{n,+}$, one can intersect it with another member so as to strictly decrease its dimension. After finitely many steps the intersection equals $\PP_{n,+}$, by finite dimensionality of the ambient box space. Since inclusion of lower degrees into degree $n$ is injective and one-click rotation interchanges the two shadings, the chosen finite family gives agreement in both shadings through degree $n$. Its intersection is realized by a commuting square by Theorem~\ref{thm:finite}. Taking the union of the chosen finite index sets over all $n\geq1$ proves the countable-subfamily assertion.
\end{proof}

\begin{corollary}\label{cor:ainfty}
Let $\lambda=\|\Gamma\|^2>4$. Suppose for every $n$ there is a finite collection of commuting squares satisfying the hypotheses of Section~2.1 with upper graph $\Gamma$ whose positive $n$-box spaces in the common graph planar algebra have intersection $\TL_{n,+}(\sqrt\lambda)$. Then the intersection of the standard invariants of all the commuting squares in these collections is $\TL(\sqrt\lambda)$ in $\GG(\Gamma)$.
\end{corollary}
\begin{proof}
Take the union of the collections over $n$. Their full intersection is Temperley--Lieb: it contains the common Temperley--Lieb planar algebra, and in each positive degree the hypothesis gives the reverse inclusion. Rotation gives the other shading.
\end{proof}

The finite collections of commuting squares in this criterion may depend on the degree. It does not require one finite collection to give Temperley--Lieb simultaneously at all depths, and is applicable to noninteger indices as well.

\begin{proposition}\label{prop:finite-depth}
If the intersection of a family as in Proposition~\ref{prop:arbitrary} has finite depth, it is already the intersection of finitely many members of the family. In particular it is realized by a single finite-dimensional nondegenerate Markov commuting square with upper graph $\Gamma$.
\end{proposition}
\begin{proof}
Let $\PP$ denote the intersection. Finite depth gives an integer $l$ such that, for every $n\geq l$, the unit of $\PP_{n+1,+}$ belongs to $\Span(\PP_{n,+}e_n\PP_{n,+})$, where $e_n$ is the common horizontal Jones projection in the $(n+1)$-box space (implementing the expectation from $M_{n-1}$ onto $M_{n-2}$, with $M_{-1}=N$). Choose a finite subfamily whose intersection $\QQ$ agrees with $\PP$ at degree $l$. Suppose $\QQ_{n,+}=\PP_{n,+}$ for some $n\geq l$. In a subfactor realization of $\QQ$, write $1=\sum_j a_j e_n b_j$ with $a_j,b_j\in\PP_{n,+}$. For $x\in\QQ_{n+1,+}$, the pull-down formula writes $x a_j e_n=c_j e_n$ with $c_j\in\QQ_{n,+}$ (the expectation formula for pull-down commutes with the first factor). Hence $x=\sum_j c_j e_n b_j\in\PP_{n+1,+}$. The reverse inclusion is automatic. Inductively all positive box spaces agree; agreement in lower degrees follows from inclusion and caps, and agreement in the negative shading follows by rotation. Thus $\QQ=\PP$, and Theorem~\ref{thm:finite} gives the asserted commuting square.
\end{proof}

For any nonempty family as in Proposition~\ref{prop:arbitrary}, write $\PP=\bigcap_{i\in I}\PP_i$. For any fixed $n$ and any chosen member $\PP_{i_0}$, the intersection of the positive $n$-box spaces is already determined by at most
\[
 1+\dim\PP_{i_0,n,+}-\dim\PP_{n,+}
\]
members, including $\PP_{i_0}$. Indeed, starting with that member, every additional member needed to obtain the desired intersection strictly decreases the dimension. Equality at degree $n$ implies equality in lower degrees by inclusion and in the other shading by rotation. If the intersection has finite depth, taking $n=l$ as in the proof of Proposition~\ref{prop:finite-depth} gives the same bound on the number of members needed to determine the entire standard invariant. In particular, the criterion of Corollary~\ref{cor:ainfty} can be checked in each degree using a finite family whose size is bounded by the dimension of a single relative commutant in that degree.

\section{Intersections of spin models}
Let $H$ be a complex Hadamard matrix of order $d\geq2$ (so $|H_{ij}|=1$ and $HH^*=dI_d$), let $U_H=d^{-1/2}H$, and write $D=D_d$ and $M=M_d(\C)$ for the diagonal and full matrix algebras. A complex Hadamard matrix whose entries are roots of unity is called a Butson Hadamard matrix. We use the spin-model commuting square of \cite[Section~2]{N10} in the column convention:
\begin{equation}\label{eq:spin}
 \begin{matrix}D&\subset&M\\\cup&&\cup\\\C&\subset&U_HDU_H^*.\end{matrix}
\end{equation}
The associated inclusion $N_H\subset M_H$ is irreducible and has index $d$. With a fixed row labeling, write $P(H)$ for its standard invariant in the common spin planar algebra of the $d$-star (with its leaves on the positive side). This is the realization of Section~2 for the common upper inclusion $D\subset M$.

\begin{theorem}\label{thm:family}
Let $H_1,\ldots,H_k$ be complex Hadamard matrices of order $d$ with a common row labeling, where $d,k\ge2$. Let $A=(a_{st})$ be a Hadamard matrix of order $k$, and put $L=(a_{st}H_t)_{s,t=1}^k$. Let $N_L\subset M_L$ be the Hadamard subfactor associated to $L$, and let $R_L$ be the intermediate factor obtained from the decomposition of its commuting square in \cite[Proposition~3.2(ii) and Corollary~3.3]{N10}. Then
\[
 [R_L:N_L]=k,\qquad [M_L:R_L]=d,\qquad P(R_L\subset M_L)\cong\bigcap_{t=1}^k P(H_t).
\]
In particular, the upper inclusion is independent, up to isomorphism of subfactors, of the choice of $A$.
\end{theorem}
\begin{proof}
Set $p_t=E_{tt}\in M_k(\C)$, $V=k^{-1/2}A$, $W=V\otimes I_d$ and $U_t=d^{-1/2}H_t$. The normalized matrix of $L$ is
\[
 U_L=W\sum_t p_t\otimes U_t.
\]
It is unitary and every entry has modulus $(kd)^{-1/2}$. In the tensor order $M_k(\C)\otimes M$, Proposition~3.2(ii) of \cite{N10}, with the directions interchanged, gives the two adjacent commuting squares
\begin{equation}\label{eq:original-decomposition}
 \begin{matrix}
 D_k\otimes D&\subset&M_k(\C)\otimes D&\subset&M_k(\C)\otimes M\\
 \cup&&\cup&&\cup\\
 \C&\subset&W(D_k\otimes I_d)W^*&\subset&U_L(D_k\otimes D)U_L^*.
 \end{matrix}
\end{equation}
Conjugating both commuting squares by $W^*$ gives
\begin{equation}\label{eq:two-squares}
 \begin{matrix}
 (V^*D_kV)\otimes D&\subset&M_k(\C)\otimes D&\subset&M_k(\C)\otimes M\\
 \cup&&\cup&&\cup\\
 \C&\subset&D_k\otimes I_d&\subset&\displaystyle\bigoplus_t p_t\otimes U_tDU_t^*.
 \end{matrix}
\end{equation}
The left-hand diagram is a commuting square because $V^*D_kV$ and $D_k$ are orthogonal maximal abelian subalgebras of $M_k(\C)$. Their products span $M_k(\C)$, so the products of the upper-left and lower-right algebras span $M_k(\C)\otimes D$. It has horizontal Markov index $k$ and vertical Markov index $kd$. Its upper horizontal graph has $d$ components, each of squared norm $k$, while the two vertical graphs (the $kd$-star and the complete bipartite graph $K_{k,d}$) are connected. The nondegenerate Markov commuting square iteration thus applies despite the disconnected upper horizontal graph. The right-hand commuting square is obtained by applying Corollary~\ref{cor:common} to the spin-model commuting squares \eqref{eq:spin} associated to $H_1,\ldots,H_k$. Its horizontal Markov index is $d$ and its vertical Markov index is $kd$ by Theorem~\ref{thm:finite}. The three column limits give $N_L\subset R_L\subset M_L$: the left-hand commuting square gives $N_L\subset R_L$ of index $k$, and the right-hand commuting square gives $R_L\subset M_L$ of index $d$. By Corollary~\ref{cor:common}, the standard invariant of $R_L\subset M_L$ is isomorphic to $\bigcap_{t=1}^kP(H_t)$, with the intersection taken in the common spin planar algebra. The right-hand commuting square in \eqref{eq:two-squares} does not depend on $V$, so the inclusion $R_L\subset M_L$ is independent, up to isomorphism, of the outer Hadamard matrix $A$.
\end{proof}

\begin{corollary}\label{cor:two-hadamard-matrices}
Let $H,K$ be complex Hadamard matrices of the same order $d\geq2$ with a common row labeling, and let
\[
 L=\begin{pmatrix}H&K\\H&-K\end{pmatrix}.
\]
For the intermediate factor $R_L$ of $N_L\subset M_L$ obtained from the commuting square decomposition in \cite{N10}, we have $[R_L:N_L]=2$, $[M_L:R_L]=d$ and
\[
 P(R_L\subset M_L)\cong P(H)\cap P(K).
\]
The intersection is taken in the spin planar algebra on the common set of $d$ row labels.
\end{corollary}
\begin{proof}
Take $k=2$ and $A=\left(\begin{smallmatrix}1&1\\1&-1\end{smallmatrix}\right)$ in Theorem~\ref{thm:family}. In particular the right-hand commuting square of \eqref{eq:two-squares} is
\[
 \begin{matrix}
 M_2(\C)\otimes D&\subset&M_2(\C)\otimes M\\
 \cup&&\cup\\
 D_2\otimes I_d&\subset&U_HDU_H^*\oplus U_KDU_K^*.
 \end{matrix}
\]
Iterating the vertical basic construction of this commuting square gives $R_L\subset M_L$. The left-hand commuting square in \eqref{eq:two-squares} gives $N_L\subset R_L$ of index two. The displayed commuting square is not of spin-model form, since its lower-left algebra is not scalar.
\end{proof}

This interpretation of \cite{N10} is different from the group-type description of twisted Fourier products in \cite{Bur15}; the inner matrices here are arbitrary. The connection between commuting square standard invariants and compact Kac algebras was studied by Banica \cite{Ban00}. In the Hopf image formalism of Banica and Bichon \cite[Section~8]{BB10}, the intertwiner spaces for a direct sum of representations are intersections of the corresponding intertwiner spaces, by the block-diagonal form of the direct sum. Banica, Bichon and Schlenker \cite[Theorem~6.8]{BBS09} also describe the quantum permutation algebra of a Di\c{t}\u{a} product as a quotient of a free wreath product. Here we identify the intersection of the embedded standard invariants with the standard invariant of the concrete intermediate subfactor inclusion $R_L\subset M_L$ in the commuting square construction of \cite{N10}.

In the cyclic coordinates of \cite[Section~3, Proposition~3.2]{BN26}, put
\[
 S_H(a,b,c,e)=\sum_{z=1}^d H_{az}\overline{H_{bz}}\,\overline{H_{cz}}H_{ez}.
\]
For $n\ge1$ the positive angle operator $T_n(H)$ on $\ell^2(\{1,\ldots,d\}^n)$ has entries
\begin{equation}\label{eq:spin-angle}
 T_n(H)(\mathbf a,\mathbf b)=d^{-n-1}\prod_{j=1}^n S_H(a_j,b_j,a_{j+1},b_{j+1}),
\end{equation}
where the word indices are cyclic. It is a positive contraction, and $P_{n,+}(H)=\ker(I-T_n(H))$ in these coordinates. Equivalently $T_n(H)=C_n(H)C_n(H)^*$ for the cyclic contraction
\begin{equation}\label{eq:cyclic}
 C_n(H)(\mathbf u,\mathbf v)=d^{-(n+1)/2}\prod_{i=1}^n H_{u_i v_i}\overline{H_{u_{i+1}v_i}}.
\end{equation}

\begin{corollary}\label{cor:angle}
Under the identification in Theorem~\ref{thm:family}, the positive $n$-box space of $R_L\subset M_L$ is
\[
 \ker\left(I-\frac1k\sum_{t=1}^k T_n(H_t)\right).
\]
If $d>4$, the upper inclusion has principal and dual principal graphs $A_\infty$ if and only if the multiplicity of the eigenvalue one of the average is the $n$th Catalan number for every $n\ge1$.
\end{corollary}
\begin{proof}
Apply the positive-contraction argument of \eqref{eq:general-angle}. The intersection contains the common Temperley--Lieb planar algebra; for $d>4$ its positive box dimensions are Catalan numbers. Equality of the dimensions gives equality of the planar algebras.
\end{proof}
If any one inner matrix has Temperley--Lieb standard invariant, then the upper inclusion has Temperley--Lieb standard invariant, regardless of the other matrices. The following section gives examples where neither inner matrix does.
\section{Temperley--Lieb subfactors from tensor-product Hadamard matrices}\label{sec:tensor}
We now construct examples in which neither of the two inner Hadamard subfactors has Temperley--Lieb standard invariant, but the standard invariant of the upper inclusion is Temperley--Lieb. In fact the two inner matrices may be equivalent. The proof uses only a tensor-product formula for the angle operators and the usual Temperley--Lieb basis in the spin planar algebra.

Let $NC(n)$ be the set of noncrossing partitions of $\{1,\ldots,n\}$, in the cyclic order, and write $\operatorname{Cat}_n=|NC(n)|=\frac{1}{n+1}\binom{2n}{n}$. For a finite set $Y$ and $\pi\in NC(n)$, let $d_\pi(\mathbf y)$ be the indicator that the letters of $\mathbf y\in Y^n$ agree within each block of $\pi$. The positive Temperley--Lieb box space in the spin planar algebra on $Y$ is spanned by the $d_\pi$: the noncrossing pairing associated to $\pi$ by fattening its blocks evaluates, up to a nonzero scalar, to this indicator. For $|Y|\geq4$ the loop parameter $\sqrt{|Y|}$ is at least two, so the Temperley--Lieb diagram trace is faithful (see \cite{JS97,J99}). As the spin evaluation preserves the picture trace, these vectors are linearly independent. Denote this span by $V_n(Y)$.

\begin{theorem}\label{thm:tensor-intersection}
Let $B,B'$ be Hadamard matrices of order $m\geq7$ whose standard invariants are Temperley--Lieb. Label the rows of $H=F_2\otimes B$ and $H'=F_2\otimes B'$ by $X=\{0,1\}\times Y$, where $Y=\{1,\ldots,m\}$ and $F_2=\left(\begin{smallmatrix}1&1\\1&-1\end{smallmatrix}\right)$. Let $\sigma$ exchange $(0,1)$ and $(1,2)$ and fix the other labels, and set $K=P_\sigma H'$, where $P_\sigma$ is the permutation matrix of $\sigma$. Then
\[
 P(H)\cap P(K)=\TL(\sqrt{2m})
\]
in the common spin planar algebra. Both inner standard invariants have positive box dimensions $2^{n-1}\operatorname{Cat}_n$ for $n\geq1$. The matrix $L=\left(\begin{smallmatrix}H&K\\H&-K\end{smallmatrix}\right)$ of order $4m$ gives an upper inclusion $R_L\subset M_L$ of index $2m$ with principal and dual principal graphs $A_\infty$.
\end{theorem}
\begin{proof}
Identify $\ell^2(X^n)$ with $\ell^2(\{0,1\}^n)\otimes\ell^2(Y^n)$ by separating the two coordinates of every letter. Formula \eqref{eq:spin-angle} gives, in these coordinates,
\[
 T_n(F_2\otimes B)=T_n(F_2)\otimes T_n(B).
\]
The factors are positive contractions, so the eigenspace of eigenvalue one is the tensor product of their fixed spaces. Directly from \eqref{eq:spin-angle}, the $(\mathbf a,\mathbf b)$ entry of $T_n(F_2)$ is $1/2$ when $\mathbf b=\mathbf a$ or $\mathbf b=1-\mathbf a$, and zero otherwise. Indeed each profile factor is two or zero according as $a_j+b_j=a_{j+1}+b_{j+1}$ modulo two or not. Writing $W_n$ for the space of functions on binary words invariant under simultaneous complementation, we have
\begin{equation}\label{eq:tensor-box}
 P_{n,+}(H)=P_{n,+}(H')=W_n\otimes V_n(Y).
\end{equation}
In particular their dimensions are $2^{n-1}\operatorname{Cat}_n$, and the same holds for $K$ by relabeling.

Fix $f\in P_{n,+}(H)\cap P_{n,+}(K)$. By \eqref{eq:tensor-box}, $f$ is invariant under the simultaneous action on the letters of a word of the group $G$ generated by the bit flip $(a,y)\mapsto(1-a,y)$ and all permutations $(a,y)\mapsto(a,g(y))$, $g\in S_Y$. Since row permutations relabel the spin coordinates in \eqref{eq:spin-angle}, $f$ is also invariant under $\sigma G\sigma^{-1}$. We claim that these two groups generate a group containing $A_X$. Let $g\in G$ be the simultaneous transposition of the second and third elements of $Y$. Then $\sigma g\sigma g^{-1}$ is a 3-cycle on $(0,1),(1,2),(1,3)$. Conjugating by $G$ gives 3-cycles on all triples consisting of one label in one bit fiber and two in the other, with three distinct $Y$-coordinates. These triples form a connected hypergraph on $X$: every pair of distinct vertices in the same fiber occurs in such a triple, and the triples also connect the two fibers.

For clarity, 3-cycles on the triples of a connected 3-uniform hypergraph generate the alternating group on its vertex set. To see this, start with one triple, on which they generate the alternating group. If a new triple meets the current set in two vertices, conjugation by its alternating group and taking inverses give the 3-cycles with the new vertex and any two old vertices, generating the alternating group on the enlarged set. If a new triple meets the current set only in $p$, with new vertices $q,r$, conjugate $(p\ q\ r)$ to $(p'\ q\ r)$ with $p'\ne p$ in the current set. The product of the first cycle and the inverse of the second is a 3-cycle on $p,q,p'$. The two-vertex argument first adds $q$, and then $r$. Connectedness permits iteration until all vertices have been added. This proves the claim.

We show that $f\in V_n(X)$. For every fixed binary word $\mathbf a$, \eqref{eq:tensor-box} implies that $f(\mathbf a,\cdot)\in V_n(Y)$. In particular on the first bit fiber we can write $f((0,y_1),\ldots,(0,y_n))=\sum_{\pi\in NC(n)}c_\pi d_\pi(\mathbf y)$. Subtract the Temperley--Lieb vector on $X$ with the same coefficients, setting $h=f-\sum_\pi c_\pi d_\pi$. Then $h$ has the same invariance under $A_X$ and the same property $h(\mathbf a,\cdot)\in V_n(Y)$: for the latter, note that $d_\pi(\mathbf a,\mathbf y)=d_\pi(\mathbf a)d_\pi(\mathbf y)$. Since $A_X$ is transitive on subsets of any prescribed size, $h$ vanishes on every word using at most $m$ distinct labels.

Suppose inductively that $h$ vanishes on words using fewer than $k$ distinct labels, where $m<k\leq\min(2m,n)$. By a relabeling in $A_X$ we may arrange the set of $k$ labels used by the given word as follows. If $k\geq9$, choose integers $l_0,l_1$ with $l_0+l_1=k$, $5\leq l_0\leq m$ and $4\leq l_1\leq m$. Choose a subset $Y_0\subseteq Y$ of size $l_0$, choose five elements of $Y_0$ to form $Z$, and choose $Y_1\subseteq Y$ of size $l_1$ containing four of those elements. These are the sets of $Y$-coordinates used in the two bit fibers, and they satisfy $|Z\cap Y_1|\geq4$. The only remaining case is $m=7$, $k=8$: take $Y_0=Y$, $|Y_1|=1$ and choose $Z\subseteq Y$ of size five disjoint from $Y_1$.

Keep the bit word fixed and let $J$ be the positions whose $Y$-coordinates belong to $Z$. Allow the $Y$-coordinates in $J$ to vary over $Z$, leaving all other letters fixed. Since the other $Y$-coordinates are outside $Z$, any noncrossing-partition indicator with a block meeting both $J$ and its complement vanishes on this restriction. Every other indicator restricts either to zero or to a noncrossing-partition indicator on $J$ in the inherited order. Thus the restriction of $h$ belongs to $V_{|J|}(Z)$. Restrict these variables further to a fixed four-element subset of $Z$. Every resulting word uses at most $k-1$ distinct labels: the first bit fiber loses at least one label, and the second has at most as many as before (in the exceptional case no variable belongs to that fiber). By induction $h$ vanishes throughout this smaller alphabet. Linear independence of the noncrossing-partition indicators on four letters now forces every coefficient of the restriction on $Z$ to vanish. In particular $h$ vanishes on the original word. This completes the induction.

Therefore the positive intersection is contained in $V_n(X)$, and the reverse inclusion follows from the common Temperley--Lieb planar subalgebra. Equality in the negative shading follows by rotation. The statement about $R_L\subset M_L$ now follows from Corollary~\ref{cor:two-hadamard-matrices}.
\end{proof}

For an explicit example take $B=B'=P_7$, Petrescu's sixth-root matrix of order seven, whose standard invariant is Temperley--Lieb by \cite[Theorem~1.1]{BN26}. Then $H=F_2\otimes P_7$ has order 14, and $K$ is obtained by interchanging rows 1 and 9. The resulting order-28 matrix $L$ has sixth-root entries and gives an $A_\infty$ upper inclusion of index 14. In this example the inner matrices are equivalent; their embedded standard invariants differ. Inequivalent inner matrices of the same order are also obtained by taking $B=P_7$ and $B'$ to be a dephased member of Petrescu's family at a transcendental phase, using \cite[Theorem~6.1]{BN26}. In the dephased matrix in \cite[Eq.~(6.1)]{BN26}, the cross ratio formed by its first two rows and columns is $te^{\pi i/3}$ at phase $t$. Thus $F_2\otimes B'$ has a transcendental cross ratio, whereas all cross ratios of $F_2\otimes P_7$ are algebraic. The set of cross ratios $h_{ij}h_{kl}\overline{h_{il}h_{kj}}$ is invariant under row and column permutations and multiplication of rows and columns by phases \cite{TZ06}.

Theorem~\ref{thm:tensor-intersection} also gives infinite families of real examples: take $B=B'$ to be a real Paley type II Hadamard matrix \cite{Paley33} of order $m=2(q+1)$, for any prime power $q\equiv1\pmod4$, $q\geq5$. Its standard invariant is Temperley--Lieb by \cite[Theorem~8.1(1)]{BN26}. The resulting real Hadamard matrix of order $8(q+1)$ has an upper inclusion of index $4(q+1)$ with principal graphs $A_\infty$. In all these examples the right-hand commuting square of \eqref{eq:two-squares} is not of spin-model form.

\section{Intersections of standard invariants in order four}
\subsection{Intersections in the one-parameter family}
An intersection of infinite depth need not be determined by a finite subfamily, even for Hadamard matrices of order four. Burstein \cite[Section~5.2 of the arXiv version]{Bur15} determines the principal graphs and isomorphism classes of the individual subfactors in the one-parameter family below. In particular, they have finite depth precisely at roots of unity and never have Temperley--Lieb standard invariant. Here we determine intersections in the fixed spin planar algebra, using the same basis for all parameters. Write $\mathbb T=\{z\in\C:|z|=1\}$.

\begin{proposition}\label{prop:four}
For $|z|=1$, let
\[
 H(z)=\begin{pmatrix}
 1&1&1&1\\1&-1&1&-1\\1&z&-1&-z\\1&-z&-1&z
 \end{pmatrix},\qquad z_j=\exp(2\pi i/2^j),\quad j\ge2.
\]
In the common four-label spin planar algebra the intersection $\bigcap_{j\ge2}P(H(z_j))$ is strictly smaller than the intersection of any nonempty finite subcollection. Nevertheless this full intersection equals $P(H(z))$ for every $z$ of infinite multiplicative order.
\end{proposition}
\begin{proof}
Label rows and columns by pairs of bits $(a,b),(x,y)$, so that $H(z)_{(a,b),(x,y)}=(-1)^{ax+by}z^{ay}$. We diagonalize the cyclic angle operator in the positive box space. For a binary word $\mathbf a$ write $\overline{\mathbf a}=1-\mathbf a$, and let $\mathcal A$ range over the pairs $\{\mathbf a,\overline{\mathbf a}\}$. Similarly let $\mathcal Y$ range over complementary pairs of binary words $\mathbf y$. For fixed $n$, the functions
\[
 \mathbf 1_{\{\mathbf a'=\mathbf a\}}(-1)^{\sum_i(b_i-b_{i+1})y_i},\qquad
 \mathbf 1_{\{\mathbf a'=\overline{\mathbf a}\}}(-1)^{\sum_i(b_i-b_{i+1})y_i}
\]
span a two-dimensional subspace of the row-word space, for each $(\mathcal A,\mathcal Y)$. The characters in the variable $\mathbf b$ are independent as $\mathcal Y$ varies, since the cyclic differences determine $\mathbf y$ modulo simultaneous complementation. Their orthogonal complement (the odd-total-parity characters in $\mathbf b$) is annihilated by $C_n(H(z))^*$, as is immediate from summation over $\mathbf b$ in \eqref{eq:cyclic}.

For completeness, put $s=\sum_i(a_i-a_{i+1})y_i\in\mathbb Z$. In the indicated two-dimensional subspace and the corresponding column subspace, using normalized characters in $\mathbf b$ and $\mathbf x$, the matrix of $C_n(H(z))$ is, up to the choice of taking its adjoint,
\[
 \frac12\begin{pmatrix}z^s&z^{-s}\\ z^{-s}&z^s\end{pmatrix}.
\]
Indeed, the character in $\mathbf x$ is $(-1)^{\sum_i(a_i-a_{i+1})x_i}$, identical for $\mathbf a$ and its complement, while the character in $\mathbf b$ determines $\mathcal Y$. The four phases are the products of the $z$-terms in \eqref{eq:cyclic}: complementing either word changes the sign of $s$, since $\sum_i(a_i-a_{i+1})=0$. The factor $1/2$ follows from $4^{-(n+1)/2}2^n$. Distinct pairs give orthogonal blocks. Therefore for $z=e^{i\theta}$, the two eigenvectors, symmetric and antisymmetric under exchange of $\mathbf a$ and $\overline{\mathbf a}$, have eigenvalues $\cos^2(s\theta)$ and $\sin^2(s\theta)$ for the positive operator $T_n(H(z))$. The eigenvectors do not depend on $z$.

For $z$ of infinite order, the fixed space is spanned by the symmetric vectors with $s=0$. These vectors belong to the fixed space for every $z_j$, while for $s\ne0$ both of the indicated eigenvalues differ from one for all sufficiently large $j$. Thus the full intersection equals the positive fixed space of an infinite-order parameter in every degree; rotation gives the negative shading as well.

To prove strictness for finite subcollections, take a nonempty finite set of indices with maximum $m$, set $L=2^{m-1}$, and take $n=2L$ with alternating $\mathbf a=(0,1,\ldots,0,1)$. Let $y_i=1$ if $a_i-a_{i+1}=1$ and $y_i=0$ otherwise. Then $s=L$. The symmetric vector
\[
 f_L(\mathbf a',\mathbf b)=\mathbf1_{\{\mathbf a'=\mathbf a\text{ or }\overline{\mathbf a}\}}(-1)^{\sum_i(b_i-b_{i+1})y_i}
\]
is fixed exactly when $z^{2L}=1$, by the eigenvalue formula. This holds for all the selected $z_j$, but not for $z_{m+1}$. Hence the finite intersection is strictly larger than the full one.
\end{proof}

\begin{corollary}\label{cor:four-pair}
Let $z,w\in\mathbb T$. If at least one of $z,w$ has infinite multiplicative order, then, for every $\zeta\in\mathbb T$ of infinite multiplicative order,
\[
 P(H(z))\cap P(H(w))=P(H(\zeta))
\]
in the common four-label spin planar algebra. In particular, this holds whenever $z/w$ has infinite multiplicative order. The upper inclusion $R_L\subset M_L$ associated to
\[
 L=\begin{pmatrix}H(z)&H(w)\\H(z)&-H(w)\end{pmatrix}
\]
has index four and standard invariant isomorphic to $P(H(\zeta))$.
\end{corollary}
\begin{proof}
By the simultaneous block diagonalization in the proof of Proposition~\ref{prop:four}, in every positive degree the fixed space for a parameter of infinite order consists precisely of the symmetric vectors in the blocks with $s=0$. Their eigenvalue is one for every parameter in $\mathbb T$. Hence $P_{n,+}(H(\zeta))\subseteq P_{n,+}(H(u))$ for all $u\in\mathbb T$, with equality for every $u$ of infinite order. If at least one of $z,w$ has infinite order, the asserted intersection follows in every positive degree, and rotation gives the other shading. If both parameters have finite order, their quotient also has finite order, proving the particular assertion. The statement about $R_L\subset M_L$ follows from Corollary~\ref{cor:two-hadamard-matrices}.
\end{proof}

By Proposition~\ref{prop:finite-depth}, the full intersection in Proposition~\ref{prop:four} has infinite depth, since no finite subfamily determines it. Nevertheless it is realized by a single spin-model commuting square.

\subsection{A Temperley--Lieb intersection with no spin-model realization}
The intersection in the preceding subsection uses the same row labeling throughout. Relabeling just one of the two matrices gives a different phenomenon, even for two finite-depth spin-model subfactors. At index four we can exclude spin-model realizations of the resulting standard invariant, not merely show that our particular commuting square is not of spin-model form.

\begin{theorem}\label{thm:four-tl}
Let $z,w\in\mathbb T$ satisfy
\[
 z^{4r}\ne1,\qquad w^{4r}\ne1\qquad(r=1,2,3).
\]
Let $\sigma=(2\ 3)$ be the permutation of the four row labels of $H(z)$ in Proposition~\ref{prop:four}, and put $K(w)=P_\sigma H(w)$, where $P_\sigma$ is its permutation matrix. In the common spin planar algebra on four labels,
\[
 P(H(z))\cap P(K(w))=\TL(2).
\]
The Hadamard matrix
\[
 L=\begin{pmatrix}H(z)&K(w)\\H(z)&-K(w)\end{pmatrix}
\]
of order eight gives an upper intermediate inclusion $R_L\subset M_L$ isomorphic to Jones' irreducible index-four subfactor with principal and dual principal graphs $A_\infty$. This inclusion is not isomorphic to any spin-model subfactor. In particular, taking $z=w=e^{2\pi i/5}$, both inner standard invariants have finite depth, whereas their intersection has infinite depth; the entries of $L$ are tenth roots of unity.
\end{theorem}
\begin{proof}
First let $\zeta\in\mathbb T$ have infinite multiplicative order. We use the row labels $(a,b)\in\{0,1\}^2$ of Proposition~\ref{prop:four}, in the order $(0,0),(0,1),(1,0),(1,1)$. For two such labels $x=(a,b)$ and $x'=(a',b')$, define functions in the positive $2$-box space of the spin planar algebra by
\[
 e(x,x')=\mathbf1_{\{x=x'\}},\qquad
 q_a(x,x')=\mathbf1_{\{a=a'\}},\qquad
 q_b(x,x')=\mathbf1_{\{b=b'\}}.
\]
In degree two the integer $s$ in the block diagonalization of Proposition~\ref{prop:four} is $(a_1-a_2)(y_1-y_2)$. The blocks with $s=0$ are precisely those with a constant binary row word $\mathbf a$ or a constant binary column word $\mathbf y$. Their symmetric fixed vectors span $q_a$, $q_a(-1)^{b-b'}$ and $1-q_a$. Since $q_a(-1)^{b-b'}=2e-q_a$, this gives
\[
 P_{2,+}(H(\zeta))=\Span\{1,e,q_a\}.
\]
The permutation $\sigma$ interchanges the two binary coordinates, so row relabeling in \eqref{eq:spin-angle} gives $P_{2,+}(K(\zeta))=\Span\{1,e,q_b\}$. The four functions $1,e,q_a,q_b$ are linearly independent, as is seen by evaluating on pairs of labels that are equal, agree only in the first coordinate, agree only in the second, or disagree in both. Thus the positive $2$-box space of $\QQ=P(H(\zeta))\cap P(K(\zeta))$ is $\Span\{1,e\}$, the Temperley--Lieb space.

The planar algebra $\QQ$ has infinite depth. Indeed, if a subfactor planar algebra $\mathcal U$ of finite depth is a planar subalgebra of a subfactor planar algebra $\mathcal V$ with the same modulus, then $\mathcal V$ has finite depth: for sufficiently large $n$ the finite-depth identity $1\in\Span(\mathcal U_{n,+}e_n\mathcal U_{n,+})$ gives $1\in\Span(\mathcal V_{n,+}e_n\mathcal V_{n,+})$. The pull-down formula, as in the proof of Proposition~\ref{prop:finite-depth}, gives $\mathcal V_{n+1,+}=\Span(\mathcal V_{n,+}e_n\mathcal V_{n,+})$ for all sufficiently large $n$. Applying this observation to $\QQ\subset P(H(\zeta))$ would contradict the infinite depth of $P(H(\zeta))$ if $\QQ$ had finite depth (cf.~Proposition~\ref{prop:four} and \cite[Section~5.2 of the arXiv version]{Bur15}). By Theorem~\ref{thm:finite}, $\QQ$ has a hyperfinite subfactor realization of index four. The classification of principal graphs at index four (\cite[p.~231]{Pop94}; see also \cite[Section~3.2, Theorem~3.2 and Figure~2]{JMS14}) leaves only $A_\infty$ and $D_\infty$ for an irreducible infinite-depth subfactor. The rooted graph $D_\infty$ has a branch at depth one and hence a positive $2$-box space of dimension three. Since $\QQ$ has scalar $1$-box space and $2$-box dimension two, its principal graph is $A_\infty$. Its box dimensions are the Catalan numbers, so its common Temperley--Lieb subalgebra is all of $\QQ$ in both shadings.

Now let $z,w$ satisfy the hypotheses of the theorem. For a binary cyclic word of length $n$, the number of transitions from $0$ to $1$ equals the number from $1$ to $0$, and each number is at most $\lfloor n/2\rfloor$. Thus the integer $s=\sum_i(a_i-a_{i+1})y_i$ satisfies $|s|\leq\lfloor n/2\rfloor$. For $1\leq n\leq6$ and $s\ne0$, the hypothesis $z^{4|s|}\ne1$ implies that neither $\cos^2(s\theta)$ nor $\sin^2(s\theta)$ is one, where $z=e^{i\theta}$. For $s=0$ the symmetric vector is fixed and the antisymmetric vector is not. The eigenvectors in Proposition~\ref{prop:four} are independent of the parameter. It follows that $P_{n,+}(H(z))=P_{n,+}(H(\zeta))$ for $n\leq6$. The same argument applies to $w$, and row relabeling gives $P_{n,+}(K(w))=P_{n,+}(K(\zeta))$ in these degrees. Hence the intersection in the theorem agrees with $\TL(2)$ through the positive $6$-box space and therefore also through the negative $6$-box space by rotation.

By Corollary~\ref{cor:two-hadamard-matrices}, the intersection is the standard invariant of the hyperfinite index-four inclusion $R_L\subset M_L$. Agreement with $\TL(2)$ through the positive $6$-box space means that the relative commutant of $R_L$ at level five in the Jones tower of $R_L\subset M_L$ (with $M_L$ at level zero) is generated by the Jones projections. The classification of index-four subfactors and the detection criterion of Popa \cite[Section~5.2, Corollary~5.2.2(iv), p.~232]{Pop94} therefore identify $R_L\subset M_L$ with Jones' irreducible index-four subfactor. In particular its principal and dual principal graphs are $A_\infty$, and its standard invariant is Temperley--Lieb. Since the intersection contains the canonical copy of $\TL(2)$ in the spin planar algebra and has the same box dimensions, equality with that copy holds in every degree. Every spin-model subfactor of index four arises from a Hadamard matrix equivalent to some $H(u)$, $u\in\mathbb T$ (see \cite{TZ06} for the order-four Hadamard classification and \cite[Section~5.2 of the arXiv version]{Bur15}). None has principal graph $A_\infty$, by Burstein's classification, so $R_L\subset M_L$ is not isomorphic to any spin-model subfactor. For $z=w=e^{2\pi i/5}$ the phase conditions hold and $H(z),K(w)$ are equivalent matrices with finite-depth standard invariants by the same classification. Their entries, and hence those of $L$, are tenth roots of unity.
\end{proof}

\paragraph{Identification of the index-four inclusion.}
Jones gave two concrete realizations of the irreducible index-four subfactor in \cite{J83}; see also \cite[Section~3.9, pp.~187--188]{Pop23}. Put
\[
 \mathcal R_j=\overline{\bigotimes}_{k\geq j}(M_2(\C),\tr),\qquad j=0,1,
\]
where the tensor products are taken in the tracial representation and $\tr$ denotes the normalized matrix trace. Let $\mathrm{SU}(2)$ act on $\mathcal R_0$ by the product action $\alpha_g=\bigotimes_{k\geq0}\operatorname{Ad}(g)$, which leaves the tail algebra $\mathcal R_1$ invariant. By \cite[Corollary~5.2.1]{Pop94}, the inclusion with index four and principal graph $A_\infty$ is unique up to isomorphism among hyperfinite subfactors. Thus, for every pair of parameters in Theorem~\ref{thm:four-tl},
\begin{equation}\label{eq:jones-fixed-point}
 (R_L\subset M_L)\cong(\mathcal R_1^{\mathrm{SU}(2)}\subset\mathcal R_0^{\mathrm{SU}(2)}).
\end{equation}
Equivalently, let $F_k$ be the flip of the $k$-th and $(k+1)$-st tensor factors in $\mathcal R_0$, and put $p_k=(1-F_k)/2$. These projections have trace $1/4$, satisfy $p_kp_{k\pm1}p_k=\tfrac14 p_k$ whenever the subscripts are nonnegative, and commute for $|k-l|\geq2$. The fixed-point algebra on each finite interval is generated by the adjacent flips, by Schur--Weyl duality. The trace-preserving expectations onto the finite tensor products commute with the product action and converge to the identity in $L^2$. Consequently the two algebras in \eqref{eq:jones-fixed-point} are generated by the respective families of projections, giving Jones' other realization
\begin{equation}\label{eq:jones-shift}
 (R_L\subset M_L)\cong\big(\{p_k:k\geq1\}''\subset\{p_k:k\geq0\}''\big).
\end{equation}
In particular, the tenth-root example realizes this classical inclusion as the upper intermediate inclusion of an order-eight Butson spin-model subfactor. These identifications concern the inclusion $R_L\subset M_L$, not the full tower $N_L\subset R_L\subset M_L$.

The same detection criterion gives a useful test for arbitrary Hadamard matrices $H,K$ of order four with a common row labeling: the associated upper intermediate inclusion of Corollary~\ref{cor:two-hadamard-matrices} is isomorphic to Jones' irreducible index-four subfactor if and only if
\[
 \dim\big(P_{6,+}(H)\cap P_{6,+}(K)\big)=132.
\]
Indeed, the intersection contains $\TL(2)$, whose positive $6$-box space has dimension $132$. Thus the dimension condition is equivalent to equality in that degree, and sufficiency follows from the classification and detection criterion in \cite[Section~5.2, Corollary~5.2.2(iv)]{Pop94}; necessity follows from the standard invariant of Jones' subfactor.

The finite-depth conclusion for the individual spin models in the tenth-root example and the infinite-depth conclusion for their intersection show that finite intersections need not preserve finite depth. Here the standard invariant is amenable, and we obtain a new realization of the classical index-four inclusion rather than a new isomorphism class. The higher-index examples in Section~\ref{sec:tensor} yield nonamenable Temperley--Lieb standard invariants, for which we do not exclude other spin-model realizations of the inclusions.

\subsection{Comparison with intersections of spin-model subfactors}
In \cite{BG25,BGK26} the canonical order-four family of Hadamard unitaries is $G_a=\frac12 P_\sigma H(ie^{ia})$, $a\in[0,\pi)$. Their commuting square has upper-left algebra $G_aD_4G_a^*$ and lower-right algebra $D_4$. Conjugation by $G_a^*$ puts it in the form \eqref{eq:spin} for the matrix $2G_a^*$. Since $G_a$ is symmetric, this matrix is $P_\sigma H(\overline{ie^{ia}})$. Bakshi, Ghosh and Kumar \cite[Theorems~3.17--3.19]{BGK26} show that $R_{G_a}\cap R_{G_b}$ is a factor and that its index in $R$ is infinite when $(a-b)/\pi\notin\mathbb Q$. In that case the quotient of the conjugate phases has infinite order; Corollary~\ref{cor:four-pair} gives an index-four realization of the intersection of the embedded standard invariants (using the same row permutation for both).

Theorem~\ref{thm:four-tl} illustrates the distinction even when the two Hadamard matrices are equivalent. For $z=w$, set $U=H(z)/2$ and $V=K(z)/2=P_\sigma U$. In the convention of \cite{BGrel25,BGK26}, take $u=U^*$ and $v=V^*=U^*P_\sigma^*$. Since $P_\sigma$ normalizes $D_4$, the upper-left algebras $uD_4u^*$ and $vD_4v^*$ coincide, so the two commuting squares are identical and give $R_u=R_v$ inside their common factor $R$. At the fifth-root parameter, $R_u\cap R_v\subset R$ therefore has finite depth, whereas our index-four upper inclusion has infinite depth and standard invariant $\TL(2)$. Conjugating the two commuting squares separately to \eqref{eq:spin} uses different unitaries and produces different embeddings in the fixed spin planar algebra. The factoriality and index results of \cite{BGK26} concern the intersection of the subfactors themselves; its standard invariant is not determined in that paper. Our results address the intersection of the embedded standard invariants instead.

We next consider infinite intersections of finite-depth standard invariants associated to finite marked groups.

\section{Infinite intersections of diagonal standard invariants}
We construct infinite intersections of finite-depth commuting square standard invariants in a common graph planar algebra. The resulting standard invariants are those of diagonal subfactors, for which hyperfinite realizations are supplied by outer group actions. We use these examples to obtain continuum many principal graphs at each square integer index $d^2$, $d\geq3$, and to show that amenability is not preserved by infinite intersections. The subfactors in this section are not irreducible.

\subsection{Commuting squares for finite marked groups}
Let $F$ be a finite group, let $(g_0,\ldots,g_{d-1})$ be a list of generators with $g_0=1$, and let $k=|F|>1$. Denote by $u_i\in M_k(\C)$ the left regular permutation matrix of $g_i$. Write $E_{ij}$ for the standard matrix units of $M_d(\C)$ and put $W=\sum_i u_i\otimes E_{ii}$. Consider
\begin{equation}\label{eq:group-square}
 \begin{matrix}
 M_k(\C)\otimes 1&\subset&M_k(\C)\otimes M_d(\C)\\
 \cup&&\cup\\
 \C&\subset&W(1\otimes M_d(\C))W^*.
 \end{matrix}
\end{equation}
The graph of the upper inclusion consists of two vertices joined by $d$ edges, independent of $F$ and $k$. The expectation onto $M_k\otimes 1$ of each $u_i u_j^*\otimes E_{ij}$ is zero for $i\ne j$ and $d^{-1}1$ for $i=j$, so this is a commuting square. The products with $M_k\otimes 1$ span the full upper-right algebra because each $u_i u_j^*$ is unitary. All four inclusion graphs are connected, and their Markov indices are $k^2$ vertically and $d^2$ horizontally. Thus \eqref{eq:group-square} satisfies the hypotheses of Section~2.1 and gives an index-$d^2$ subfactor.

For $\alpha=(i_1,\ldots,i_n)$ put
\[
 w_F(\alpha)=g_{i_1}g_{i_2}^{-1}g_{i_3}\cdots g_{i_n}^{(-1)^{n-1}},\qquad
 u_\alpha=u_{i_1}u_{i_2}^{-1}\cdots u_{i_n}^{(-1)^{n-1}}.
\]
Let $E_{\alpha\beta}$ denote matrix units of $M_d^{\otimes n}$. The positive box space in the common graph planar algebra is
\begin{equation}\label{eq:word-algebra}
 \PP_{n,+}(F)=\Span\{E_{\alpha\beta}:w_F(\alpha)=w_F(\beta)\}.
\end{equation}
Here the ambient positive box space is $M_d^{\otimes n}$; the matrix factor $M_k$ cancels in the relative commutant. To verify the formula directly, the upper tower is $M_k\otimes M_d^{\otimes n}$ and its Jones projection at the next level is the rank-one projection $d^{-1}\sum_{i,j}E_{ij}\otimes E_{ij}$ on the last two factors. The lower tower is
\[
 W_n(1\otimes M_d^{\otimes n})W_n^*,\qquad
 W_n=\sum_\alpha u_\alpha\otimes E_{\alpha\alpha}.
\]
This follows by induction: $W_{n+1}$ is $W_n\otimes1$ times the controlled unitary with exponent $(-1)^n$ on the new label; it gives the preceding lower algebra on the preceding matrix factors. Also $W_{n+1}$ commutes with the last Jones projection, because the two last factors $u_i^{(-1)^{n-1}}u_i^{(-1)^n}$ cancel when their labels agree. The preceding lower algebra and the Jones projection generate the stated next algebra, as in the ordinary matrix-factor tower. The intersection with $(M_k\otimes 1)'$ consists of the terms with $u_\alpha u_\beta^*$ scalar. A left regular permutation matrix is scalar only for the identity, proving \eqref{eq:word-algebra} by compactness. The negative box spaces are obtained by the shifted commutant formula, or by rotation. These are the usual untwisted diagonal standard invariants (cf.\ \cite{BDG10}); the above computation fixes their common embedding without using a classification theorem. Since $F$ is finite and generated by the marked list, the resulting standard invariant has finite depth, as also follows from the inclusion matrices described next.

\subsection{Intersections over finite quotients}
Let $G=\langle g_1,\ldots,g_{d-1}\rangle$ be an infinite finitely generated residually finite group, with $g_0=1$. Consider all its nontrivial finite quotients $F$ with the induced marked lists, and embed their standard invariants as in \eqref{eq:word-algebra}. Residual finiteness gives
\begin{equation}\label{eq:group-limit}
 \bigcap_F \PP_{n,+}(F)=\Span\{E_{\alpha\beta}:w_G(\alpha)=w_G(\beta)\}.
\end{equation}
Indeed each space is spanned by a subset of one fixed matrix-unit basis, and a word equality holds in every finite quotient precisely when it holds in $G$. Since the ambient negative spaces and the rotation operations are fixed, this determines the full intersection. The right-hand side of \eqref{eq:group-limit} is the positive box space of the untwisted diagonal standard invariant associated to the marked group $G$ (see \cite[Theorem~4.5]{BDG10}, with trivial cocycle). Such standard invariants have hyperfinite realizations by \cite[Corollary~4.6]{BDG10}. In this case an explicit realization of index $d^2$ is obtained as follows: take an outer action $\beta$ of $G$ on the hyperfinite II$_1$ factor $R$ (for example, the Bernoulli action) and the diagonal inclusion
\[
 \big\{\operatorname{diag}(\beta_{g_0^{-1}}(x),\ldots,\beta_{g_{d-1}^{-1}}(x)):x\in R\big\}\subset M_d(R).
\]
We have written the inverses in the diagonal entries to match the word convention in \eqref{eq:word-algebra}. Indeed, in the matrix model of the Jones tower the successive embeddings apply the diagonal action and its inverse alternately on the last factor $R$, adding one $M_d$ tensor factor at a time. At degree $n$ the action in the entry indexed by $\alpha=(i_1,\ldots,i_n)$ is the automorphism associated to $w_G(\alpha)^{-1}$. By outerness, two such entries have a nonzero intertwiner exactly when their group labels agree, and in that case the intertwiners are scalars. The resulting matrix-unit model has the common inclusions, normalized traces and Jones projections $d^{-1}\sum_{i,j}E_{ij}\otimes E_{ij}$ on successive tensor factors. To compare the caps, the normalized right cap is the normalized partial trace over the last matrix factor. The normalized left cap on the positive box spaces is the commutant expectation given by the Pimsner--Popa basis $\{\sqrt d\,E_{ij}\otimes1_R\}_{i,j}$ for the diagonal inclusion. Indeed, its reconstruction formula follows by applying the diagonal expectation to each matrix entry. Since the index is $d^2$, the commutant expectation on matrix coefficients is
\[
 x\longmapsto \frac1d\sum_{i,j}(E_{ij}\otimes1)x(E_{ji}\otimes1),
\]
which is the normalized partial trace over the first matrix factor, with the identity reinserted. In the shifted tower the same computation uses the inverse diagonal action and the corresponding matrix units, so the negative-shading caps agree as well, under the basic-construction identifications. These are exactly the cap formulas of the ambient matrix-factor tower (the unnormalized caps have the extra modulus factor $d$). Equivalently, these are the untwisted diagonal planar operations of \cite{BDG10}. This identifies the full planar algebra with the intersection in the common graph coordinates. The index is $d^2$, as for the usual diagonal inclusion. If the marked generators and the identity are distinct, its first relative commutant is $\C^d$.

We compute the principal graph of \eqref{eq:group-limit}. At each degree its matrix blocks are indexed by the group elements represented by the alternating words of that length. Inclusion appends a letter to both paths, so it sends a block labeled by $h$ to the blocks labeled by $hg_i^{(-1)^n}$ in the next degree, with one edge per label. The Jones projection from degree $n+1$ to degree $n+2$ identifies the blocks at degrees $n$ and $n+2$ bearing the same group label: appending two equal letters to an alternating word does not change its value, and the corresponding Jones projection is $d^{-1}\sum_{i,j}E_{ij}\otimes E_{ij}$ on the last two factors. More explicitly, a diagonal matrix unit $E_{\alpha\alpha}$ at degree $n$, multiplied in the degree-$n+2$ algebra by this projection, gives the nonzero rank-one projection $d^{-1}\sum_{i,j} E_{(\alpha,i,i),(\alpha,j,j)}$ in the block labeled by $w_G(\alpha)$. This verifies the identifications of vertices under the basic construction. Since $g_0=1$, the reachable labels increase within each parity, and every element of $G$ is eventually reached in both parities. Thus the principal graph is the connected bipartite graph on two copies of $G$, with an edge from the even vertex $h$ to the odd vertex $hg_i$ for every $i$. The root is the even identity vertex. Collapsing the edges labeled $0$ identifies the two copies of $G$ and gives the undirected Cayley graph for $g_1,\ldots,g_{d-1}$ (up to loops and edge multiplicities, which do not affect distances). In particular the principal graph is quasi-isometric to $G$: passage along one edge changes the group label by at most one generator, and every generator step can be realized by two edges using an identity edge. The same finite-graph description for finite $F$ proves finite depth in the preceding subsection.

In this example the finite intersections themselves have finite depth. In fact, given finite quotients $G\to F_j$, $1\le j\le k$, let $F$ be the image of $G$ in $\prod_j F_j$ under the product homomorphism. Two words represent the same element of $F$ if and only if their images agree in every $F_j$. Formula \eqref{eq:word-algebra} therefore gives $\PP(F)=\bigcap_{j=1}^k\PP(F_j)$, with the chosen embeddings. Enumerating the nontrivial finite quotients and taking these product images produces a decreasing sequence of finite-depth standard invariants that agrees exactly with \eqref{eq:group-limit} in each fixed degree from some point onward.

\subsection{Principal graphs at square integer indices}
\begin{theorem}\label{thm:many-graphs}
For every integer $d\geq3$, there exist continuum many pairwise nonisomorphic principal graphs of hyperfinite subfactors of index $d^2$ whose standard invariants arise as intersections of countable families of finite-depth commuting square standard invariants embedded in one common graph planar algebra. Every nonempty finite intersection in each family has finite depth.
\end{theorem}
\begin{proof}
Chong and Wise \cite{CW23} construct continuum many pairwise non-quasi-isometric residually finite groups generated by two elements. For each such group $G=\langle a,b\rangle$, use the marked list
\[
 (1,a,b,\underbrace{1,\ldots,1}_{d-3})
\]
in the construction of Section~7.2. There are countably many finite quotients of a finitely generated group with their induced markings, up to marked isomorphism. The common upper graph for the commuting squares \eqref{eq:group-square} has two vertices and $d$ edges. The intersection \eqref{eq:group-limit} has the hyperfinite diagonal realization described in Section~7.2, with index $d^2$. The computation of its principal graph there applies also to lists with repetitions, which merely give parallel edges. In particular this graph is quasi-isometric to $G$. Distinct quasi-isometry classes of the groups therefore give nonisomorphic principal graphs. The finite intersections are the standard invariants of finite marked groups by the product-quotient argument of Section~7.2.
\end{proof}

\subsection{Amenability and infinite intersections}
For a finite-index extremal subfactor, amenability of the standard invariant is equivalent to the square of the norm of the principal graph being equal to the Jones index \cite{Pop99}. The following example shows that amenability is not preserved under the intersections considered in this paper, even when each finite intersection has finite depth.

\begin{corollary}\label{cor:amenability}
For every integer $d\geq3$, there exists a decreasing sequence of finite-depth commuting square standard invariants of index $d^2$, embedded in the graph planar algebra of the graph with two vertices joined by $d$ edges, whose intersection is the standard invariant of a hyperfinite subfactor with principal graph the infinite $d$-regular tree. In particular the resulting standard invariant is nonamenable, whereas every finite intersection is amenable. The squared norm of the principal graph of the intersection is $4(d-1)<d^2$.
\end{corollary}
\begin{proof}
In the construction of Section~7.2 take $G=\mathbb F_{d-1}$ with marked list $(1,g_1,\ldots,g_{d-1})$, where $g_1,\ldots,g_{d-1}$ are free generators. The free group is residually finite, so we may choose a sequence of finite quotients separating its elements, and replace the first $r$ quotients by the image in their direct product. The resulting standard invariants are decreasing by \eqref{eq:word-algebra}, have finite depth, and agree with \eqref{eq:group-limit} in each fixed degree for all sufficiently large $r$. Their intersection has the hyperfinite diagonal realization described in Section~7.2.

By the computation of the principal graph in Section~7.2, its vertices are the two copies of $G$, and its edges join the even vertex $h$ to the odd vertices $h,hg_1,\ldots,hg_{d-1}$. The edges joining the two copies of each $h$ form a matching. Contracting these edges gives the Cayley graph of the free group with its free generators, a tree. Conversely the bipartite graph is obtained from this tree by replacing each vertex by an edge and attaching the incident edges to the appropriate endpoints. It is therefore a tree, and every vertex has degree $d$.

The adjacency operator of the infinite $d$-regular tree has norm $2\sqrt{d-1}$. For completeness, orient the edges toward a fixed end of the tree, so that each vertex has one neighbor in that direction and $d-1$ in the opposite direction. Summing the inequality $2|a b|\leq (d-1)^{-1/2}|a|^2+(d-1)^{1/2}|b|^2$ over edges, with $a$ the value at the endpoint toward the end, gives the upper bound $2\sqrt{d-1}$. For the reverse bound, on the ball of radius $m$ about a fixed root take the function with value $(d-1)^{-j/2}$ at distance $j$ from the root and zero elsewhere. Its Rayleigh quotient is
\[
 \frac{2md/\sqrt{d-1}}{1+md/(d-1)}\longrightarrow 2\sqrt{d-1}.
\]
Thus the squared norm of the principal graph is $4(d-1)$, strictly smaller than $d^2$ for $d\geq3$. The assertion about amenability follows.
\end{proof}

For example, at index nine the principal graphs of the finite intersections have squared norm nine, while the infinite intersection has squared graph norm eight. Thus eventual agreement of the box spaces in each fixed degree does not imply convergence of the principal graph norms.

\subsection{Obstruction to realization by a single commuting square}
\begin{corollary}\label{cor:single-square}
For each $d\geq3$, all but countably many of the principal graphs in Theorem~\ref{thm:many-graphs} cannot occur for subfactors obtained by iterating a single finite-dimensional nondegenerate Markov commuting square with factorial column limits. In particular, arbitrary intersections of finite-depth commuting square standard invariants need not be realizable by a single such commuting square.
\end{corollary}
\begin{proof}
The countability theorem of \cite[Theorem~1.1(ii)]{NP26} supplies the obstruction. First, factoriality of the column limits forces the two vertical inclusion graphs to be connected. Indeed, a connected component of a disconnected vertical inclusion graph determines a nonzero proper projection central in both algebras of that inclusion. This projection commutes with the corresponding Jones projection, since it belongs to the smaller algebra. Inductively it remains central at every subsequent level of the column tower and hence gives a nontrivial central projection in the column limit. The semilinear argument of \cite{NP26} for unweighted principal graphs also permits a disconnected horizontal graph with common Markov index. Indeed, for fixed matrix-block sizes, collect the inclusion coefficients in matrix units, their conjugates, trace data and indices in a finite tuple $\mathbf c$. Its polynomial relation ideal over $\overline{\mathbb Q}$ determines the field $\overline{\mathbb Q}(\mathbf c)$ with its marked coefficients. All relative commutants, inclusions and Jones projections are computed by algebraic operations and linear equations over this field, using compactness in the form of \cite[Theorem~C.1]{BCEGP}. The conjugates are included in $\mathbf c$ so that all the adjoint coefficients required in these computations are available in the field. For two tuples with the same relation ideal, the coefficient-field isomorphism taking one marked tuple to the other extends to an isomorphism of their algebraic closures. The relative commutant algebras over these algebraic closures are split semisimple: their scalar extensions to $\C$ are the finite-dimensional relative commutant algebras, so their radicals vanish, and the base fields are algebraically closed. The induced semilinear isomorphisms identify the simple summands and preserve the multiplicities of each inclusion, since these multiplicities are determined by the ranks of the images of minimal idempotents in the matrix summands. They also carry each Jones projection to the corresponding Jones projection and hence identify the ideals generated by these projections, including their supporting central idempotents. Thus the identifications of the vertices under the basic construction, as well as the new vertices and their incident edges, are preserved at every level. Consequently the relation ideal determines the unweighted rooted principal graph by the semilinear argument of \cite[Section~3]{NP26}. No connectivity of the initial horizontal graphs is needed for this argument. There are countably many relation ideals, since the polynomial ring over $\overline{\mathbb Q}$ in finitely many variables is countable and Noetherian, and countably many lists of matrix-block sizes. Apply Theorem~\ref{thm:many-graphs}.
\end{proof}

Here the countability obstruction itself is the one in \cite{NP26}; the additional point is that the graphs arise from intersections of finite-depth commuting square standard invariants in a fixed finite graph planar algebra. The examples are reducible.

\Needspace{8\baselineskip}
\medskip
\noindent\textbf{AI statement.} While working on my 2010 paper \cite{N10}, I noticed that elements of the relative commutants of the upper inclusion in the two-block Di\c{t}\u{a}--Haagerup construction appeared to satisfy the commutation conditions for both spin models at once. This suggested to me that the standard invariant of the upper inclusion should be the intersection of their standard invariants. With the help of OpenAI's ChatGPT, I made this observation precise in every degree and extended the construction to commuting squares with a common upper inclusion graph. I also used ChatGPT to refine the exposition. I take full responsibility for the mathematical content of this paper.

\Needspace{6\baselineskip}

\end{document}